\documentclass[11pt]{article}
\usepackage{latexsym,bm}
\usepackage{mathrsfs}
\usepackage{amsmath,amsthm,amssymb,mathtools}
\usepackage{graphicx}
\usepackage{color}
\usepackage[noadjust]{cite}
\usepackage{array}
\usepackage{stfloats}
\usepackage{caption}
\usepackage{epstopdf}
\usepackage{upgreek}
\usepackage{enumitem}
\usepackage{tikz}
\usepackage[colorlinks,linkcolor=blue,anchorcolor=blue,citecolor=blue]{hyperref}

\usepackage[top=2.5cm,bottom=2.5cm,left=2.8cm,right=2.2cm]{geometry}
\normalsize\rm
\allowdisplaybreaks[4]
\makeatletter
\@addtoreset{equation}{section}
\makeatother

\usepackage{indentfirst}
\theoremstyle{plain}
\newtheorem{theorem}{Theorem}[section]
\newtheorem{corollary}[theorem]{Corollary}
\newtheorem{lemma}[theorem]{Lemma}
\newtheorem{question}{Question}
\newtheorem{proposition}[theorem]{Proposition}
\theoremstyle{definition}
\newtheorem{definition}[theorem]{Definition}
\theoremstyle{plain}

\newcommand{\K}{\mathcal{K}}
\newcommand{\KE}{\mathcal{K}^{\mathrm{nb}}_{E}}
\newcommand{\KV}{\mathcal{K}^{\mathrm{nb}}_{V,\mathrm{hit}}}

\newcommand{\Evec}{\overrightarrow{E}}
\newcommand{\one}{\mathbf{1}}
\newcommand{\R}{\mathbb{R}}

\newcommand{\Sym}{\operatorname{Sym}}
\newcommand{\vol}{\operatorname{vol}}
\begin{document}
\renewcommand\figurename{Fig.}

\begin{center}
{{\huge Extremal problems for nonbacktracking Kemeny's constant}} \\[18pt]

{\Large  Wei Li$^{1}$, Wensheng Sun$^{1}$, Yujun Yang$^{2}$\footnotemark[1]}\\[6pt]
{\footnotesize
$^{1}$ School of Mathematics and Information Sciences, Yantai University, Yantai, Shandong, 264005, China\\
$^{2}$ Department of Mathematics and Artificial Intelligence, Qilu University of Technology (Shandong Academy of Sciences), Jinan, Shandong, 250100, China}
\end{center}

\footnotetext[1]{Corresponding author. \\ E-mail addresses: \texttt{lw0210math@163.com}, \texttt{wensheng07002@163.com}, \texttt{yangyujun@qlu.edu.cn}(Y. Yang)}

\vspace{1mm}

\begin{abstract}
 Let $G$ be a connected simple undirected graph of order $n$ and size $m$ such that $\delta(G)\ge 2$ and $G$ is not a cycle. A nonbacktracking random walk on $G$ is a random walk in which, at each step, the walker is not permitted to return to the vertex occupied one step earlier.  We study two Kemeny constants associated with this walk: the directed-edge constant $\KE(G)$ and the vertex first-hitting-time constant $\KV(G)$. The former is the expected time to first reach a uniformly chosen target directed edge from any fixed initial directed edge, where the two orientations of each edge of $G$ are regarded as distinct states. The latter is the expected first hitting time of a target vertex when the initial and target vertices are sampled independently with probabilities proportional to their degrees and the first step is chosen uniformly among the neighbors of the initial vertex.

In this paper, we obtain a cubic lower bound for $\KV(G)$ from graphs consisting of two cliques joined by a chain of four-cycles. This gives a negative answer to the question raised by Breen et al. (2026) of whether $\KV(G)$ always admits an $O(n^2)$ upper bound. We also prove that $\KV(G)\le 1+\KE(G)$, which yields a cubic lower bound for $\KE(G)$ from the same construction. Furthermore, we establish the universal upper bound $\KE(G)\le 18mn$. Consequently, the maximum of each constant over all such graphs of order $n$ is $\Theta(n^3)$. This also resolves the extremal growth question raised by Breen et al. (2023), who asked whether quadratic growth is the largest possible order.

Finally, we determine the exact maximum of $\KE(G)$ among connected simple bicyclic graphs of order $n$ with minimum degree at least two and characterize all extremal graphs. For $n\ge 6$, the unique extremal graph, up to isomorphism, consists of two vertex-disjoint cycles of lengths $\lceil n/2\rceil$ and $\lfloor n/2\rfloor$ joined by a single edge. This extends the extremal result of Breen et al. (2023) for cycle barbells to all such bicyclic graphs. The cases $n=4,5$ are determined separately.



\end{abstract}

\section{Introduction}\label{sec:introduction}
Kemeny's constant measures the mean time required by a finite irreducible Markov chain to reach a target chosen according to its stationary distribution. The stationary average of the hitting time is independent of the initial state, so it defines a single numerical invariant of the chain \cite{KemenySnell,Hunter}. For random walks on graphs, this invariant connects first hitting times, the spectrum of the transition matrix, and effective resistance. Its extremal behavior concerns the maximum magnitude of this average passage time under constraints imposed by the order, size, or structural properties of a graph. For the simple random walk on the vertices of a connected graph of order $n$, the largest possible Kemeny's constant has order $\Theta(n^3)$; the upper bound follows from the commute-time identity and elementary resistance bounds via graph distance \cite{LevinPeres}, and dense subgraphs joined by a long path yield the matching lower bound. Breen et al.~\cite{BreenBarbell} investigated this invariant for barbell graphs and determined its maximum within this family. Such graphs consist of two dense subgraphs with large stationary-distribution mass separated by a long connecting path.

A natural variant of the simple random walk is the nonbacktracking random walk, in which the walker is prohibited from immediately returning to the previously visited vertex. Such walks have attracted considerable attention in recent years \cite{AlonEtAl, FasinoEtAl, GloverKempton, KemptonWeighted, Kemptontheorem, Krzakala, Torres}. Unlike the simple random walk, the next step of a nonbacktracking walk depends on both the current vertex and the vertex visited immediately before it. Consequently, by recording each step as a directed edge, the walk can be represented as a Markov chain whose state space consists of the directed edges of the underlying undirected graph. Breen et al.~\cite{BreenEtAl2023} introduced Kemeny's constant for the nonbacktracking chain on directed edges, denoted by $\KE(G)$, which measures the expected time to travel from any fixed initial directed edge to a uniformly chosen target directed edge. Throughout this paper, an \textbf{admissible graph} is a connected simple graph with minimum degree at least two that is not a cycle. These assumptions ensure that the directed-edge chain is defined and irreducible. The exclusion of cycles is necessary: on a cycle, the two orientations form distinct closed classes. If an admissible graph has $m$ edges, the stationary distribution of its nonbacktracking chain is uniform on its $2m$ directed edges.

The distinction between vertex and edge state spaces is relevant when comparing Kemeny's constants. Let $\K_V^{\mathrm{sr}}(G)$ and $\K_E^{\mathrm{sr}}(G)$ denote Kemeny's constants for the simple random walk on vertices and directed edges, respectively, as defined in \cite{BreenEtAl2023}. The former is the classical Kemeny's constant, namely the expected hitting time from a fixed vertex to a target vertex chosen according to the stationary distribution, whereas the latter is the expected hitting time from a fixed directed edge to a uniformly chosen target directed edge. For a connected graph $G$ with $n$ vertices and $m$ edges, Breen et al.~\cite{BreenEtAl2023} proved that $\K_E^{\mathrm{sr}}(G)=\K_V^{\mathrm{sr}}(G)+2m-n$. For admissible regular and biregular graphs, they proved that $\KE(G)<\K_E^{\mathrm{sr}}(G)$ with finitely many exceptions. More recently, Breen et al.~\cite{BreenEtAl2026} introduced a vertex-space nonbacktracking analogue of Kemeny's constant based on first hitting times, which we denote by $\KV(G)$; see \eqref{eq:vertex-hit-kemeny} for its definition. They raised the following question concerning its order of growth.
\begin{question}[\cite{BreenEtAl2026}]\label{q1}
Does the vertex-space nonbacktracking Kemeny's constant always admit an $O(n^2)$ upper bound?
\end{question}

A related question concerns the extremal order of growth of the edge-space nonbacktracking Kemeny's constant. Breen et al.~\cite{BreenEtAl2023} observed that the largest order of growth among the examples they considered was quadratic in the number of vertices. They also noted that comparisons in terms of graph order are more subtle in the edge-space setting, since the underlying Markov chain has $2m$ states, which may be quadratic in $n$. In this context, they raised the following question.
\begin{question}[\cite{BreenEtAl2023}]\label{q2}
What is the largest possible order of growth of the edge-space nonbacktracking Kemeny's constant among graphs on $n$ vertices?
\end{question}

The results of this paper answer both questions. First, to answer Question~\ref{q1}, we construct a family of admissible graphs consisting of two cliques joined by a chain of four-cycles, as shown in Fig.~\ref{fig:construction}. For every sufficiently large $n$, this construction yields an admissible graph $G_n$ of order $n$ such that
\[
\KV(G_n)\ge\left(\frac{1}{648}+o(1)\right)n^3.
\]
This gives a negative answer to Question~\ref{q1}. Next, to answer Question~\ref{q2}, for $n\ge 4$, let
\[
M_E(n)=\max\{\KE(G):G\text{ is admissible and }|V(G)|=n\}.
\]
We prove that $\KV(G)\le 1+\KE(G)$ for every admissible graph $G$. Thus, the preceding cubic lower bound for $\KV$ also gives a cubic lower bound for $\KE$. Furthermore, we establish the universal upper bound $\KE(G)\le 18mn\le 9n^2(n-1)$. Consequently, $M_E(n)=\Theta(n^3)$, which completely resolves Question~\ref{q2}.

In addition to these two growth results, we determine the maximum of the edge-space nonbacktracking Kemeny's constant among connected simple bicyclic graphs with minimum degree at least two. A \textbf{cycle barbell} $CB(k,a,b)$ consists of two vertex-disjoint cycles of lengths $a,b\ge3$ joined by a path on $k\ge2$ vertices, whose endpoints are identified with one vertex of each cycle. Its order is $a+b+k-2$ and its size is $a+b+k-1$. Breen et al.~\cite{BreenEtAl2023} derived an exact formula for $\KE(CB(k,a,b))$ and proved that, among all cycle barbells of order $n\ge6$, the maximum is attained by $CB(2,\lceil n/2\rceil,\lfloor n/2\rfloor)$. Their computations for admissible bicyclic graphs of order at most $20$ also suggested that, for $n\ge6$, the maximum is attained by a cycle barbell.

Our main result settles this remaining extremal problem by extending the cycle-barbell extremal theorem to all connected simple bicyclic graphs with minimum degree at least two. For $n\ge 6$ the unique maximizer, up to isomorphism, is $CB(2,\lceil n/2\rceil,\lfloor n/2\rfloor)$, and its value is
\[
\KE\!\left(CB\left(2,\left\lceil\frac n2\right\rceil,
\left\lfloor\frac n2\right\rfloor\right)\right)
=
\begin{cases}
\dfrac{11n^2+14n+2}{4(n+1)},&n\text{ even},\\[6pt]
\dfrac{11n^2+14n+1}{4(n+1)},&n\text{ odd}.
\end{cases}
\]
The unique maximizer for $n=4$ is $K_4$ with one edge removed, with value $301/30$. For $n=5$, it consists of two triangles with exactly one common vertex, with value $49/4$.

The remainder of the paper is organized as follows. In Section~\ref{sec:preliminaries}, we introduce the notation and recall standard facts about Kemeny's constant and nonbacktracking random walks. In Section~\ref{sec:cubic-lower-vertex-km}, we establish a cubic lower bound for the vertex first-hitting-time nonbacktracking Kemeny's constant, which gives a negative answer to Question~\ref{q1} for this definition. In Section~\ref{sec:cubic-gr-km}, we prove general upper and lower bounds for the directed-edge nonbacktracking Kemeny's constant and determine its extremal order of growth, thereby resolving Question~\ref{q2}. In Section~\ref{sec:maximum-Kemeny-constant }, we derive closed formulas for the nonbacktracking Kemeny's constant of bicyclic graphs and determine the unique extremal graph. Finally, we conclude the paper in Section~\ref{sec:conclusion}.

\section{Preliminaries}\label{sec:preliminaries}
In this section, we introduce the notation and recall basic facts about Kemeny's constant and nonbacktracking random walks. Throughout this paper, all graphs are finite, simple, connected, and undirected unless otherwise stated. Let $G=(V(G),E(G))$ be a graph of order $n=|V(G)|$ and size $m=|E(G)|$. For $v\in V(G)$, write $d(v)$ for its degree and $\delta(G)$ for the minimum degree of $G$. As in the introduction, $G$ is admissible if $\delta(G)\ge 2$ and $G$ is not a cycle. The nonbacktracking matrix of an admissible graph is irreducible by a result of Glover et al.~\cite[Proposition~2.3]{GloverKempton}. Its transition matrix has the same pattern of positive entries and is therefore irreducible as well.

\subsection{Kemeny's constant of a finite chain}

Let $P$ be the transition matrix of a finite irreducible Markov chain with state space $\Omega$, where $|\Omega|=q$, and let $\pi=(\pi_x)_{x\in\Omega}$ be its stationary distribution. For $x,y\in\Omega$, let $H_P(x,y)$ denote the mean first hitting time of $y$ starting from $x$, with $H_P(x,x)=0$. Kemeny's constant is defined by
\[
\K(P)=\sum_{y\in\Omega}\pi_y H_P(x,y),
\]
which is independent of the initial state $x$. Averaging over the initial state gives
\begin{equation}\label{eq:double-average}
\K(P)=\sum_{x,y\in\Omega}\pi_xH_P(x,y)\pi_y.
\end{equation}
Let $1=\lambda_1,\lambda_2,\ldots,\lambda_q$ be the eigenvalues of $P$, counted with algebraic multiplicities. Then
\begin{equation}\label{eq:kemeny-spectral}
\K(P)=\sum_{j=2}^{q}\frac{1}{1-\lambda_j}.
\end{equation}
These identities hold for every finite irreducible Markov chain, without requiring reversibility or aperiodicity; see~\cite{KemenySnell,Hunter}.

The spectral formula~\eqref{eq:kemeny-spectral} also gives the following identity in terms of the characteristic polynomial.

\begin{lemma}\label{lem:char-derivative}
Let $P$ be an irreducible transition matrix, and let $\chi_P(t)=\det(tI-P)=(t-1)g(t)$, where $g(1)\ne 0$. Then
\[
\K(P)=\frac{g'(1)}{g(1)}.
\]
\end{lemma}

\begin{proof}
 Since $P$ is irreducible, the eigenvalue $1$ is simple, so we can write $\chi_P(t)=(t-1)\prod_{j=2}^{q}(t-\lambda_j)$. Hence $g(t) = \prod_{j=2}^q (t - \lambda_j)$. Taking the logarithmic derivative of $g(t)$ at $t = 1$ yields
\[
\frac{g'(1)}{g(1)}=\sum_{j=2}^{q}\frac{1}{1-\lambda_j}=\K(P). \qedhere
\]
\end{proof}

\subsection{Nonbacktracking random walks}
A nonbacktracking walk cannot immediately reverse the edge just traversed. It can therefore be represented as a Markov chain on directed edges. For an admissible graph $G$, the directed-edge nonbacktracking transition matrix $P_{\mathrm{nb}}$ is defined by
\begin{equation}\label{eq:Pnb}
P_{\mathrm{nb}}\big((u,v),(x,y)\big)=
\begin{cases}
\dfrac{1}{d(v)-1},&x=v\text{ and }y\ne u,\\[4pt]
0,&\text{otherwise}.
\end{cases}
\end{equation}
Every row sums to one. Moreover, for a fixed target arc $(v,w)$, the possible predecessors are the $d(v)-1$ arcs $(u,v)$ with $u\ne w$, each contributing $1/(d(v)-1)$. Thus every column also sums to one, so $P_{\mathrm{nb}}$ is doubly stochastic and its stationary distribution is uniform on $\vec E(G)$, with $\pi_E(e)=1/(2m)$ for every directed edge $e$. By \eqref{eq:double-average}, the directed-edge nonbacktracking Kemeny's constant is given by
\begin{equation}\label{eq:edge-average}
\KE(G)=\K(P_{\mathrm{nb}})=\frac{1}{(2m)^2}\sum_{e,f\in\Evec(G)}H_{\mathrm{nb}}(e,f).
\end{equation}

For the vertex-space version, consider a  random walk $(X_t)_{t\ge0}$ on $G$ that starts at a vertex $u$, chooses its first step uniformly among the neighbors of $u$, and subsequently follows the nonbacktracking rule. For $v\in V(G)$ , let $T_v=\inf\{t\ge0:X_t=v\}$ be the first hitting time of $v$. The matrix of nonbacktracking first hitting times  $M_V^{\mathrm{nb}}$ is defined entrywise by
\[
M_V^{\mathrm{nb}}(u,v)=
\begin{cases}
\mathbb E[T_v\mid X_0=u], & u\ne v,\\[3pt]
0, & u=v.
\end{cases}
\]
Following Breen et al.~\cite[Definition~3.1]{BreenEtAl2026}, the vertex first-hitting-time Kemeny's constant is
\begin{equation}\label{eq:vertex-hit-kemeny}
\KV(G)
=\pi^T M_V^{\mathrm{nb}}\pi=\sum_{u,v\in V(G)}
\pi_u M_V^{\mathrm{nb}}(u,v)\pi_v,
\end{equation}
where $\pi$ is the column vector with entries $\pi_v=d(v)/(2m)$. Unlike the usual Markov-chain random-target identity, a fixed-start stationary target average need not be independent of the starting vertex.

\section{A cubic lower bound for the vertex first-hitting-time Kemeny's constant}\label{sec:cubic-lower-vertex-km}

In this section, we establish a cubic lower bound for the vertex first-hitting-time nonbacktracking Kemeny's constant. To this end, we construct a family of admissible graphs consisting of two cliques joined by a chain of 4-cycles. By estimating the success probability of a crossing attempt and the expected waiting time following a failure, we obtain a lower bound on the expected crossing time between the two cliques. We then use this bound to estimate the contributions from vertex pairs lying in different cliques, thereby establishing a cubic lower bound for the Kemeny's constant and giving a negative answer to Question~\ref{q1}.

\begin{figure}[htbp]
\centering
\begin{tikzpicture}[scale=0.95,every node/.style={font=\small}]
\draw (-0.7,0) ellipse (0.7 and 0.85);
\draw (7.1,0) ellipse (0.7 and 0.85);
\node at (-0.8,0) {$K_s$};
\node at (7.2,0) {$K_s$};
\draw (0,0)--(0.85,0.65)--(1.7,0)--(0.85,-0.65)--cycle;
\draw (4.7,0)--(5.55,0.65)--(6.4,0)--(5.55,-0.65)--cycle;
\draw[densely dotted] (1.7,0)--(2.45,0.55);
\draw[densely dotted] (1.7,0)--(2.45,-0.55);
\draw[densely dotted] (3.95,0.55)--(4.7,0);
\draw[densely dotted] (3.95,-0.55)--(4.7,0);
\node at (3.2,0) {$\cdots$};
\foreach \p in {(0,0),(0.85,0.65),(1.7,0),(0.85,-0.65),(4.7,0),(5.55,0.65),(6.4,0),(5.55,-0.65)} \fill \p circle (1.6pt);
\node at (0.12,-0.45) {$x_0$};
\node at (1.7,-0.45) {$x_1$};
\node at (4.65,-0.45) {$x_{\ell-1}$};
\node at (6.28,-0.45) {$x_\ell$};
\node[above=3pt] at (0.85,0.65) {$a_0$};
\node[below=3pt] at (0.85,-0.65) {$b_0$};
\node[above=3pt] at (5.55,0.65) {$a_{\ell-1}$};
\node[below=3pt] at (5.55,-0.65) {$b_{\ell-1}$};
\end{tikzpicture}
\caption{The graph $G_{s,\ell}$, shown schematically. Each outlined region represents a clique $K_s$; consecutive branch vertices are joined by a four-cycle.}
\label{fig:construction}
\end{figure}
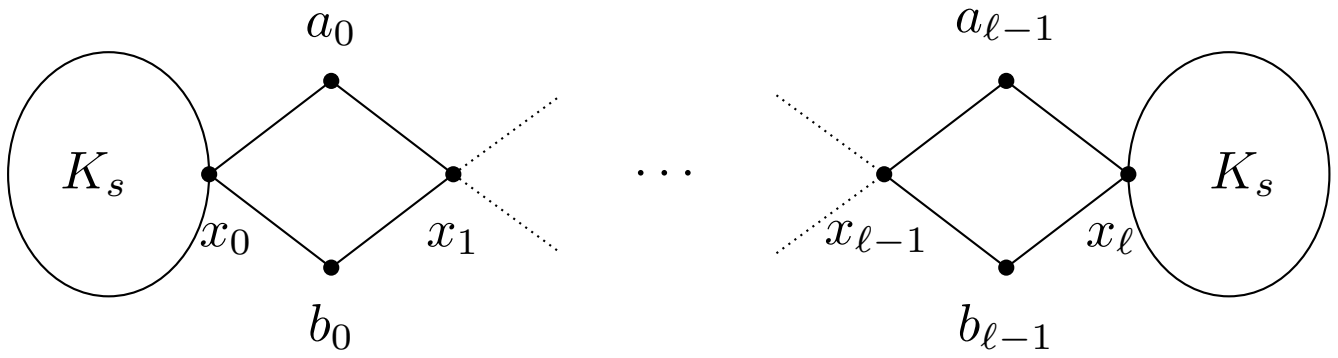

\begin{definition}\label{def:clique-chain}
Let $s\ge 3$ and $\ell\ge 1$ be integers. The graph $G_{s,\ell}$ is constructed as follows. Take two vertex-disjoint copies of $K_s$ with distinguished vertices $x_0$ and $x_\ell$, respectively, and add new vertices $x_1,\ldots,x_{\ell-1}$. For each $i\in\{0,\ldots,\ell-1\}$, join $x_i$ and $x_{i+1}$ by two internally vertex-disjoint paths $x_i a_i x_{i+1}$ and $x_i b_i x_{i+1}$, where all vertices $a_i,b_i$ are new and mutually distinct. Thus, the two cliques are connected by a chain of $\ell$ 4-cycles; see Fig.~\ref{fig:construction}.
\end{definition}

By construction, $G_{s,\ell}$ is simple and connected. The vertices $x_0,x_\ell$ have degree $s+1$, each $x_i$ with $1\le i\le\ell-1$ has degree four, and each $a_i,b_i$ has degree two. All remaining clique vertices have degree $s-1$. Consequently, $G_{s,\ell}$ is admissible, with $|V(G_{s,\ell})|=2s+3\ell-1$ and $|E(G_{s,\ell})|=s(s-1)+4\ell$.

A crossing attempt starts when the directed-edge walk takes one of the arcs $(x_0,a_0)$ or $(x_0,b_0)$, and it succeeds if the walk reaches $x_\ell$ before returning to $x_0$ from the right.

\begin{lemma}\label{lem:crossing-probability}
The probability that a crossing attempt in $G_{s,\ell}$ succeeds is $p_\ell=2/(\ell+1).$
\end{lemma}

\begin{proof}
If $\ell=1$, the walk reaches $x_1$ on its next step, so the success probability is one, as claimed. Assume $\ell\ge 2$. For $1\le i\le \ell-1$, let $p_i^+$ be the probability of reaching $x_\ell$ before returning to $x_0$, conditioned on arriving at $x_i$ from the left, and let $p_i^-$ be the analogous probability conditioned on arriving at $x_i$ from the right. Suppose the walk arrives at $x_i$ from the left. The vertex $x_i$ has four neighbors; since the edge just used is forbidden, two admissible choices continue to the right and one returns to the left. Therefore
\begin{equation}\label{eq:recurrence-left}
p_i^+=\frac{2}{3}p_{i+1}^++\frac{1}{3}p_{i-1}^-.
\end{equation}
If the walk arrives from the right, one admissible choices continue to the right and two return to the left, so
\begin{equation}\label{eq:recurrence-right}
p_i^-=\frac{1}{3}p_{i+1}^++\frac{2}{3}p_{i-1}^-.
\end{equation}
The boundary conditions are $p_0^-=0$ and  $p_\ell^+=1$. Solving \eqref{eq:recurrence-left} for $p_{i+1}^+$ and substituting the result into \eqref{eq:recurrence-right} yields
\[
\begin{pmatrix}
p_{i+1}^+\\
p_i^-
\end{pmatrix}
=
M
\begin{pmatrix}
p_i^+\\
p_{i-1}^-
\end{pmatrix},
\
M=
\begin{pmatrix}
\frac{3}{2}&-\frac{1}{2}\\[2pt]
\frac{1}{2}&\frac{1}{2}
\end{pmatrix}.
\]
Set $M=I+N$, where $N=\begin{pmatrix}1/2&-1/2\\1/2&-1/2\end{pmatrix}$. A direct multiplication gives $N^2=0$, and hence
$M^{\ell-1}=I+(\ell-1)N$. Thus
\[
\begin{pmatrix}p_\ell^+\\ p_{\ell-1}^-\end{pmatrix}
=M^{\ell-1}\begin{pmatrix}p_1^+\\ p_0^-\end{pmatrix}
=
\begin{pmatrix}
\frac{\ell+1}{2}p_1^+\\[2pt]
\frac{\ell-1}{2}p_1^+
\end{pmatrix}.
\]
Since $p_\ell^+=1$, it follows that $p_1^+=2/(\ell+1)$. Once the walk enters the first four-cycle, the next step to $x_1$ is deterministic, so the success probability of an attempt is $p_\ell=p_1^+=2/(\ell+1)$.
\end{proof}

After a failed attempt, the walk is in one of the states $(a_0,x_0)$ or $(b_0,x_0)$. For distinct vertices $u,v$ of the left clique other than $x_0$, let $E_A,E_B,E_C$ denote the expected times until the next crossing attempt from states $(x_0,u)$, $(u,v)$, and $(u,x_0)$, respectively. By symmetry, these expectations depend only on the state type.

\begin{lemma}\label{lem:return-wait}
The expected time from the end of a failed attempt to the beginning of the next attempt is $E_R=(s^2-s+2)/2$.
\end{lemma}

\begin{proof}
From a state of type $A$, the walk must move to another ordinary clique vertex, so
\begin{equation}\label{eq:EA}
E_A=1+E_B.
\end{equation}
From a state of type $B$, there are $s-2$ admissible next vertices: one is $x_0$ and $s-3$ are ordinary clique vertices. Therefore
\begin{equation}\label{eq:EB}
E_B=1+\frac{1}{s-2}E_C+\frac{s-3}{s-2}E_B.
\end{equation}
From a state of type $C$, the previously visited clique vertex is forbidden. Among the remaining $s$ neighbors of $x_0$, two begin a crossing attempt and $s-2$ return to the clique. Hence
\begin{equation}\label{eq:EC}
E_C=1+\frac{s-2}{s}E_A.
\end{equation}
Eqs.~\eqref{eq:EA} and ~\eqref{eq:EB} give $E_A=s-1+E_C$. Substituting \eqref{eq:EC} yields $E_A=s+(s-2)E_A/s$, and hence $E_A=s^2/2$. Immediately after a failed attempt, one of the two chain neighbors of $x_0$ is forbidden. Of the remaining $s$ choices, one begins the next attempt immediately and $s-1$ enter the clique in a state of type $A$. Consequently,
\[
E_R=1+\frac{1}{s}\cdot 0+\frac{s-1}{s}E_A
=1+\frac{s-1}{s}\cdot\frac{s^2}{2}
=\frac{s^2-s+2}{2}.
\]
\end{proof}

\begin{lemma}\label{lem:crossing-delay}
Let $(E_t)_{t\ge0}$ be the directed-edge nonbacktracking chain on $G_{s,\ell}$, started from any directed edge whose endpoints lie in the left clique. Define $T_{\mathrm L\to\mathrm R}=\inf\{t\ge 0:E_t=(u,x_\ell)\text{ for some }u\in N(x_\ell)\}$. Then
\[
\mathbb{E}T_{\mathrm L\to\mathrm R}\ge F_{s,\ell}:=\frac{(\ell-1)(s^2-s+2)}{4}.
\]
The same bound holds with left and right interchanged.
\end{lemma}

\begin{proof}
For $\ell=1$, the claimed lower bound is zero and follows from nonnegativity. Assume $\ell\ge 2$. By Lemma~\ref{lem:crossing-probability}, each attempt succeeds with probability $p_\ell=2/(\ell+1)$. The two possible starting states of an attempt are interchanged by an automorphism of $G_{s,\ell}$. Thus, conditional on the entire history before an attempt begins, its success probability is always $p_\ell$. Attempts end almost surely, and the irreducibility of the finite chain ensures a finite mean waiting time for the next attempt. By the strong Markov property, the number $N$ of failed attempts before the first successful one satisfies $\mathbb P(N\ge j)=(1-p_\ell)^j$ for every integer $j\ge 0$. In particular,

\[
\mathbb{E}N=\sum_{j\ge 1}\mathbb{P}(N\ge j)=\frac{1-p_\ell}{p_\ell}=\frac{\ell-1}{2}.
\]
Once a crossing attempt ends in failure, the expected waiting time before the next crossing attempt  is $E_R$ from Lemma~\ref{lem:return-wait}. On the event $N\ge j$, let $W_j$ be the waiting time following the $j$th failure, and set $W_j=0$ otherwise. Conditional on the history up to that failure, the strong Markov property gives mean waiting time $E_R$, regardless of which return arc was used. Therefore, by summing nonnegative expectations,
\[
\mathbb{E}\left[\sum_{j\ge 1}W_j\right]
=\sum_{j\ge 1}\mathbb{P}(N\ge j)E_R
=\mathbb{E}N\,E_R
=\frac{\ell-1}{2}\cdot\frac{s^2-s+2}{2}.
\]
The total crossing time also includes the time spent in the attempts themselves and the initial wait before the first attempt. Thus
 \[
\mathbb{E}T_{\mathrm L\to\mathrm R}
\ge F_{s,\ell}:=\frac{(\ell-1)(s^2-s+2)}4.
\]
An automorphism interchanges the two cliques, so the same argument proves the reverse-direction bound.
\end{proof}

\begin{lemma}\label{lem:vertex-edge-comparison}
Let $G$ be an admissible graph. Then $\KV(G)\le 1+\KE(G).$
\end{lemma}

\begin{proof}
Let $O(u)=\{(u,w):uw\in E(G)\}$ and $I(v)=\{(w,v):wv\in E(G)\}$. For a directed edge $e$, let
$H_{\mathrm{nb}}(e,I(v))$ denote the expected first hitting time of $I(v)$ for the directed-edge nonbacktracking chain starting from $e$, with $H_{\mathrm{nb}}(e,I(v))=0$ if $e\in I(v)$. For distinct vertices $u,v$, the first step selects a neighbor of $u$ uniformly, so each directed edge $e\in O(u)$ is chosen with probability $1/d(u)$. Conditional on this choice, the expected remaining time to reach $v$ is $H_{\mathrm{nb}}(e,I(v))$. Therefore
\begin{equation}\label{eq:vertex-hit-set}
M_V^{\mathrm{nb}}(u,v)
=1+\frac{1}{d(u)}\sum_{e\in O(u)}H_{\mathrm{nb}}(e,I(v)).
\end{equation}
Using $\pi_u=d(u)/(2m)$ and Eq.~\eqref{eq:vertex-hit-set}, we obtain
\[
\begin{aligned}
\KV(G)
&=
\sum_{u,v\in V(G)}\pi_uM_V^{\mathrm{nb}}(u,v)\pi_v\\
&=
\sum_{u\ne v}\pi_u
\left[
1+\frac{1}{d(u)}
\sum_{e\in O(u)}H_{\mathrm{nb}}(e,I(v))
\right]\pi_v\\
&=
\sum_{u\ne v}\pi_u\pi_v
+
\frac{1}{(2m)^2}
\sum_{u\ne v}d(v)
\sum_{e\in O(u)}H_{\mathrm{nb}}(e,I(v))\\
&\le
1+\frac{1}{(2m)^2}
\sum_{e\in\overrightarrow{E}(G)}
\sum_{v\in V(G)}
d(v)H_{\mathrm{nb}}(e,I(v)).
\end{aligned}
\]
For each $f\in I(v)$, the directed-edge chain must enter $I(v)$
no later than it first visits $f$, so $H_{\mathrm{nb}}(e,I(v))\le H_{\mathrm{nb}}(e,f)$.
Since $|I(v)|=d(v)$, summing over $f\in I(v)$ gives
\[
d(v)H_{\mathrm{nb}}(e,I(v))
\le
\sum_{f\in I(v)}H_{\mathrm{nb}}(e,f).
\]
Consequently,
\[
\begin{aligned}
\KV(G)
&\le 1+\frac{1}{(2m)^2}\sum_{e\in\Evec(G)}\sum_{v\in V(G)}\sum_{f\in I(v)}H_{\mathrm{nb}}(e,f)\\
&=1+\frac{1}{(2m)^2}\sum_{e,f\in\Evec(G)}H_{\mathrm{nb}}(e,f)\\
&=1+\KE(G),
\end{aligned}
\]
where the last equality follows from \eqref{eq:edge-average}.
\end{proof}

\begin{proposition}\label{prop:vertex-lower}
For the graph $G_{s,\ell}$,
\[
\KV(G_{s,\ell})\ge 2\left(\frac{(s-1)^2}{2m}\right)^2F_{s,\ell},
\]
where $m=s(s-1)+4\ell$. In particular, when $s=\ell=t$,
\begin{equation}\label{eq:vertex-lower-t}
\KV(G_{t,t})\ge \frac{(t-1)^5(t^2-t+2)}{8t^2(t+3)^2}
=\left(\frac18+o(1)\right)t^3.
\end{equation}
\end{proposition}

\begin{proof}
Let $U_{\mathrm L}$ and $U_{\mathrm R}$ be the vertex sets of the left and right cliques, excluding $x_0$ and $x_\ell$, respectively. Every vertex in $U_{\mathrm L}\cup U_{\mathrm R}$ has degree $s-1$, so
\[
\pi(U_{\mathrm L})=\pi(U_{\mathrm R})=\frac{(s-1)^2}{2m}.
\]
For any $u\in U_{\mathrm L}$ and $v\in U_{\mathrm R}$, every possible first step from $u$ gives a directed edge $e\in O(u)$ lying
entirely in the left clique. Since every walk from $e$ to $I(v)$ must first reach $x_\ell$, Lemma~\ref{lem:crossing-delay}
yields $H_{\mathrm{nb}}(e,I(v))\ge\mathbb{E}T_{\mathrm L\to\mathrm R}\ge F_{s,\ell}$. It follows from \eqref{eq:vertex-hit-set} that
\[
M_V^{\mathrm{nb}}(u,v)=1+\frac{1}{d(u)}\sum_{e\in O(u)}H_{\mathrm{nb}}(e,I(v))\ge 1+F_{s,\ell}\ge F_{s,\ell}.
\]
The same holds from $U_{\mathrm R}$ to $U_{\mathrm L}$. Retaining only these cross-clique ordered pairs in $\pi^TM_V^{\mathrm{nb}}\pi$ yields
\[
\begin{aligned}
\KV(G_{s,\ell})
&=
\sum_{u,v\in V(G_{s,\ell})}
\pi_uM_V^{\mathrm{nb}}(u,v)\pi_v\\
&\ge
\sum_{u\in U_{\mathrm L}}\sum_{v\in U_{\mathrm R}}
\pi_u M_V^{\mathrm{nb}}(u,v)\pi_v
+
\sum_{u\in U_{\mathrm R}}\sum_{v\in U_{\mathrm L}}
\pi_uM_V^{\mathrm{nb}}(u,v)\pi_v\\
&\ge
2\pi(U_{\mathrm L})\pi(U_{\mathrm R})F_{s,\ell}
=
2\left(\frac{(s-1)^2}{2m}\right)^2F_{s,\ell}.
\end{aligned}
\]
For $s=\ell=t$, substituting $m=t(t+3)$ and $F_{t,t}=(t-1)(t^2-t+2)/4$ gives \eqref{eq:vertex-lower-t}.
\end{proof}

\begin{theorem}\label{thm:vertex-theta}
For every sufficiently large $n$, there is an admissible graph $G_n$ of order $n$ such that
\[
\KV(G_n)\ge\left(\frac{1}{648}+o(1)\right)n^3.
\]
In particular, Question~5 of \cite{BreenEtAl2026} has a negative answer for the first-hitting-time definition $\pi^TM_V^{\mathrm{nb}}\pi$.
\end{theorem}

\begin{proof}
Choose an integer $\ell=\ell_n$ such that
\[
\ell\equiv n+1\pmod 2,
\
\left|\ell-\frac{n+1}{9}\right|\le 1,
\]
and put $s=s_n=(n+1-3\ell)/2$. Integers of the prescribed parity are spaced two apart, so such an $\ell$ exists. Then $s$ is an integer, $2s+3\ell-1=n$, $s=n/3+O(1)$, and $\ell=n/9+O(1)$. For all sufficiently large $n$, these parameters satisfy $s\ge 3$ and $\ell\ge 1$. Let $G_n=G_{s,\ell}$. Then $G_n$ has order exactly $n$, and
\[
m=s(s-1)+4\ell=s^2+O(n),\
\frac{(s-1)^2}{2m}=\frac12+o(1).
\]
Also,
\[
F_{s,\ell}=\frac{(\ell-1)(s^2-s+2)}4=\left(\frac{1}{324}+o(1)\right)n^3.
\]
Proposition~\ref{prop:vertex-lower} now gives
\[
\KV(G_n)\ge 2\left(\frac12+o(1)\right)^2\left(\frac{1}{324}+o(1)\right)n^3
=\left(\frac{1}{648}+o(1)\right)n^3.
\]
The ratio $s:\ell=3:1$ maximizes the leading term $\ell s^2/8$ in this lower bound under $2s+3\ell=n+O(1)$: writing $s=\alpha n+O(1)$ gives the coefficient $\alpha^2(1-2\alpha)/24$, whose maximum on $0\le\alpha\le 1/2$ is attained at $\alpha=1/3$.
\end{proof}

A cubic lower bound for $\KV(G)$ was also obtained in \cite{Evie} using a different family of graphs. In the construction of \cite{Evie}, two cliques are joined by a path with a $5$-cycle attached to each internal vertex of the path. In contrast, our construction joins two cliques by a chain of $4$-cycles and thus yields a family of $2$-edge-connected graphs. Consequently, our result shows that the proposed $O(n^2)$ upper bound fails even for $2$-edge-connected graphs.

\section{Cubic growth of the directed-edge nonbacktracking Kemeny's constant} \label{sec:cubic-gr-km}

In this section, we resolve Question~\ref{q2}. We first establish an upper bound for the directed-edge nonbacktracking Kemeny's constant by applying additive reversibilization and estimating effective resistances in the associated weighted graph. We then derive a cubic lower bound using the graph construction from Section~\ref{sec:cubic-lower-vertex-km} together with the comparison between the vertex first-hitting-time and directed-edge Kemeny's constants. Finally, we combine these bounds with the same comparison to establish cubic extremal growth for both constants.

For a real square matrix $X$, we use the notation $\operatorname{Sym}(X)=(X+X^T)/2$ to denote its symmetric part. For real symmetric matrices $X$ and $Y$ of the same order, write $X\preceq Y$ if $Y-X$ is positive semidefinite.

\begin{lemma}\label{lem:reversibilization}
Let $P$ be an irreducible doubly stochastic matrix, and let $S=(P+P^T)/2$ be its additive reversibilization. Then
\[
\K(P)\le \K(S).
\]

\end{lemma}
\begin{proof}
Let $\mathcal{H}=\{x\in\R^q:\one^Tx=0\}$. Since $P$ is doubly stochastic, both $P$ and $P^T$ preserve $\mathcal{H}$. The eigenvalue $1$ of $P$ is simple, so the restriction $A=(I-P)|_{\mathcal{H}}$ is invertible. Likewise, $H=(A+A^T)/2=(I-S)|_{\mathcal{H}}$ is positive definite. Indeed, $S$ is the transition matrix of a connected reversible chain, and $I-S$ has kernel exactly $\operatorname{span}\{\one\}$.

Set $C=H^{-1/2}(A-H)H^{-1/2}$. Since $A-H=(A-A^T)/2$, the matrix $C$ is real and skew-symmetric. We have $A=H^{1/2}(I+C)H^{1/2}$, so $A^{-1}=H^{-1/2}(I+C)^{-1}H^{-1/2}.
$ Taking the symmetric part and using $C^T=-C$ gives
\begin{align*}
\Sym(A^{-1})
&=\frac{A^{-1}+A^{-T}}{2}\\
&=H^{-1/2}\frac{(I+C)^{-1}+(I-C)^{-1}}{2}H^{-1/2}\\
&=H^{-1/2}(I-C^2)^{-1}H^{-1/2}.
\end{align*}
Because $C$ is skew-symmetric, $-C^2$ is positive semidefinite. Hence $I-C^2\succeq I$, and therefore $(I-C^2)^{-1}\preceq I$. It follows that $\Sym(A^{-1})\preceq H^{-1}$. The trace of a matrix equals the trace of its symmetric part. Furthermore, the trace of $A^{-1}$ on $\mathcal{H}$ is $\K(P)$, while the trace of $H^{-1}$ on $\mathcal{H}$ is $\K(S)$. Taking traces yields the asserted inequality.
\end{proof}

Apply Lemma~\ref{lem:reversibilization} to $P=P_{\mathrm{nb}}$.
The resulting matrix $S=(P_{\mathrm{nb}}+P_{\mathrm{nb}}^T)/2$
is symmetric and stochastic, and it serves as the transition
matrix of a weighted undirected graph $\mathcal L_{\mathrm{nb}}(G)$
whose vertices are the directed edges of $G$.
Specifically, distinct vertices $e$ and $f$ are adjacent whenever
$S(e,f)>0$, and the edge joining them is assigned conductance
$c(e,f):=S(e,f)$. For $e=(u,v)$ and $f=(v,w)$ with $w\ne u$, the nonbacktracking
transition rule gives $P_{\mathrm{nb}}(e,f)=1/(d(v)-1)$ and
$P_{\mathrm{nb}}(f,e)=0$. Thus,
\begin{equation}\label{eq:state-conductance}
c(e,f)=S(e,f)
=\frac{P_{\mathrm{nb}}(e,f)+P_{\mathrm{nb}}(f,e)}{2}
=\frac{1}{2(d(v)-1)}.
\end{equation}
The resistance of this edge is therefore $2(d(v)-1)$.
Since $S$ has zero diagonal and each row sums to one,
every vertex of $\mathcal L_{\mathrm{nb}}(G)$ has weighted degree one. Thus the volume of $\mathcal L_{\mathrm{nb}}(G)$, defined as the sum of its weighted degrees, is
\begin{equation}\label{eq:state-volume}
\vol\big(\mathcal{L}_{\mathrm{nb}}(G)\big)=\sum_{e\in\Evec(G)}1=2m.
\end{equation}

To estimate the effective resistance in $\mathcal{L}_{\mathrm{nb}}(G)$, we first record a degree-sum bound for geodesics.
\begin{lemma}[Feige et al.~\cite{Feige}]\label{lem:geodesic-degree}
If $Q$ is a shortest path in a simple graph of order $n$, then
\[
\sum_{v\in V(Q)}d(v)\le 3n.
\]
\end{lemma}

\begin{lemma}\label{lem:resistance-diameter}
Let $G$ be an admissible graph of order $n$. For any two states $e,f\in\Evec(G)$, the effective resistance between $e$ and $f$ in $\mathcal{L}_{\mathrm{nb}}(G)$ satisfies
$R_{\mathrm{eff}}(e,f)\le 18n.$
\end{lemma}

\begin{proof}
Since $G$ is not a cycle and $\delta(G)\ge 2$, choose a vertex $z$ with $d(z)\ge 3$. Let $\mathcal{H}_z$ be the set of the $2d(z)$ directed edges incident with $z$.

We first show that every state can be joined to $\mathcal{H}_z$ by a path of resistance at most $6n$. Let $e=(x,y)\in\Evec(G)$. If $z\in\{x,y\}$, then $e\in\mathcal{H}_z$ and the required path has resistance zero. Otherwise, choose an endpoint $p\in\{x,y\}$ with minimum distance to $z$, and let $Q:p=v_0,v_1,\ldots,v_\ell=z$ be a shortest $p$--$z$ path, where $\ell\ge 1$. If $p=y$, then $v_1\ne x$: otherwise $x$ would be closer to $z$ than $y$. Hence $(x,y),(y,v_1),(v_1,v_2),\ldots,(v_{\ell-1},z)$ is a path in $\mathcal{L}_{\mathrm{nb}}(G)$. If $p=x$, then $v_1\ne y$, and because $\mathcal{L}_{\mathrm{nb}}(G)$ is undirected we may use the path $(x,y),(v_1,x),(v_2,v_1),\ldots,(z,v_{\ell-1}).$
In either case, by \eqref{eq:state-conductance}, the total resistance is at most
\[
2\sum_{v\in V(Q)\setminus\{z\}}(d(v)-1)\le 2\sum_{v\in V(Q)}d(v)\le 6n,
\]
where the last inequality follows from Lemma~\ref{lem:geodesic-degree}.

It remains to connect states inside $\mathcal{H}_z$.
For each $u\in N(z)$, write $I_u=(u,z)$ and $O_u=(z,u)$. By the nonbacktracking rule, the edges of the
subgraph induced by $\mathcal{H}_z$ are precisely $I_uO_v$ with $u\ne v$. Thus this subgraph is isomorphic to
$K_{d(z),d(z)}$ with the perfect matching $\{I_uO_u:u\in N(z)\}$ removed. Since $d(z)\ge 3$, its diameter is three.
Moreover, each edge has resistance $2(d(z)-1)$. Hence any two states in $\mathcal{H}_z$ can be joined
by a path whose total resistance is at most $3\cdot 2(d(z)-1)\le 6n.$ Concatenating the two paths to $\mathcal{H}_z$ with a path inside $\mathcal{H}_z$ gives an $e$--$f$ walk of total resistance at most $18n$. Deleting closed subwalks yields a path with no greater resistance. Effective resistance is at most the sum of the edge resistances on that path, proving the lemma.
\end{proof}

\begin{theorem}\label{thm:cubic-upper-edge}
Let $G$ be an admissible graph with $n$ vertices and $m$ edges. Then
\[
\KE(G)\le 18mn\le 9n^2(n-1).
\]
\end{theorem}

\begin{proof}
Set $S=(P_{\mathrm{nb}}+P_{\mathrm{nb}}^T)/2$. By Lemma~\ref{lem:reversibilization}, $\KE(G)\le\K(S)$. The weighted commute-time identity \cite[Proposition~10.7]{LevinPeres}, together with \eqref{eq:state-volume}, gives $H_S(e,f)+H_S(f,e)=2mR_{\mathrm{eff}}(e,f).$ Average this identity over both initial and terminal states. Since the stationary distribution is uniform, \eqref{eq:double-average} yields
\begin{align*}
\K(S)&=\frac{1}{(2m)^2}\sum_{e,f\in\Evec(G)}\bigl(H_S(e,f)\bigr)\\
&=\frac{1}{2(2m)^2}\sum_{e,f\in\Evec(G)}\bigl(H_S(e,f)+H_S(f,e)\bigr)\\
&=\frac{1}{4m}\sum_{e,f\in\Evec(G)}R_{\mathrm{eff}}(e,f)\le\frac{(2m)^2}{4m}\,18n=18mn,
\end{align*}
where the last inequality follows from Lemma~\ref{lem:resistance-diameter}. Finally, $m\le\binom n2$, which gives the second bound.
\end{proof}

\begin{theorem}\label{thm:edge-theta}
$M_E(n)=\Theta(n^3)$.
\end{theorem}

\begin{proof}
The result follows from Theorems~\ref{thm:vertex-theta} and~\ref{thm:cubic-upper-edge}, together with Lemma~\ref{lem:vertex-edge-comparison}.
\end{proof}

Similarly, for $n\ge 4$, define $M_V(n)=\max\{\KV(G):G\text{ is admissible and }|V(G)|=n\}$.

\begin{corollary}\label{cor:vertex-theta}
$M_V(n)=\Theta(n^3)$.
\end{corollary}

\begin{proof}
The result follows from Theorems~\ref{thm:vertex-theta} and~\ref{thm:edge-theta}, together with Lemma~\ref{lem:vertex-edge-comparison}.
\end{proof}

\section{Maximum nonbacktracking Kemeny's constant of bicyclic graphs with minimum degree at least two}\label{sec:maximum-Kemeny-constant }

\subsection{Bicyclic kernels and characteristic polynomials}\label{sec:kernels}
In this subsection, we  first determine the possible kernels of connected simple bicyclic graphs with minimum degree at least two. We then establish a determinant reduction by eliminating intermediate directed-edge variables along paths whose internal vertices have degree two. Applying this reduction to the three graph families yields explicit formulas for the characteristic polynomials of their nonbacktracking transition matrices.

The kernel of such a graph $G$ is the multigraph obtained by suppressing all vertices of degree two. It may contain loops and parallel edges. The graph $G$ is a subdivision of its kernel: each non-loop edge is replaced by a path of length at least one joining its endpoints, and each loop is replaced by a cycle through its incident vertex. The possible kernel of $G$ has one of the following three forms.
\begin{itemize}
\item\textbf{Cycle-barbell kernel}: The kernel consists of two vertices joined by a single edge, with one loop at each vertex. Subdividing this kernel yields the \textbf{cycle-barbell graph} $B(a,b,r)$, formed from disjoint cycles $C_a$ and $C_b$ by joining one selected vertex of each cycle with a path of $r\ge 1$ edges, where $a,b\ge 3$. In the notation of Breen et al.~\cite{BreenEtAl2023}, $B(a,b,r)=CB(r+1,a,b)$.

\item \textbf{Figure-eight kernel}: The kernel consists of a single vertex with two loops. Subdividing the two loops gives the \textbf{figure-eight graph} $F(a,b)$, where cycles $C_a$ and $C_b$ share this unique common vertex and all remaining vertices are distinct, with $a,b\ge 3$.

\item \textbf{Theta kernel}: The kernel consists of two vertices joined by three parallel edges. Subdividing the three multiple edges produces the \textbf{theta graph} $\Theta(a,b,c)$, which has three internally disjoint paths between the two vertices with lengths $a,b,c$. To ensure the graph is simple, at most one of these path lengths can be equal to one.
\end{itemize}

\begin{lemma}\label{lem:bicyclic-classification}
Let $G$ be a connected simple graph of order $n$ and size $n+1$ with $\delta(G)\geq2$. Then $G$ is isomorphic to precisely one of the following graphs: a cycle barbell $B(a,b,r)$, a figure-eight graph $F(a,b)$, or a theta graph $\Theta(a,b,c)$.
\end{lemma}
\begin{proof}
Since $m = n+1$ and $\delta(G)\ge 2$, we have $\sum_{v\in V(G)} (d(v)-2) = 2m-2n = 2$. Every summand is a nonnegative integer. Hence either one vertex has degree four and all other vertices have degree two, or two vertices have degree three and all other vertices have degree two.

Suppress every maximal path whose internal vertices have degree two to obtain a connected multigraph $H$ with the same cyclomatic number as $G$. The vertex set of $H$ consists exactly of those vertices of $G$ whose degree is different from two. Loops are allowed in $H$, and each loop contributes two to the degree of its incident vertex.

If $G$ contains a vertex of degree four, then $H$ has exactly one vertex of degree four. In this case $H$ is formed by two loops attached to this single vertex, and subdividing these loops yields a figure-eight graph.

Suppose instead that $G$ has exactly two vertices $u,v$ of degree three. Let $x$ denote the number of edges of $H$ connecting $u$ and $v$, and let $\ell_u,\ell_v$ denote the number of loops at $u$ and $v$, respectively. Then $x+2\ell_u =x+2\ell_v =3$, so $\ell_u=\ell_v$. The only integer solutions are $(x,\ell_u,\ell_v)=(3,0,0)$ and $(1,1,1)$. The first case yields three parallel edges between $u$ and $v$, whose subdivision produces a theta graph. The second case corresponds to one edge joining $u$ and $v$, with one loop attached to each vertex; subdividing edges gives a cycle barbell. These three kernel families are pairwise nonisomorphic, so the kernel of $G$ is uniquely determined up to isomorphism.
\end{proof}
Let $H$ be a connected multigraph with minimum degree at least two, where each loop contributes two to the degree. Suppose that replacing every edge $e$ of $H$ by a path of length $\ell_e\ge 1$, with all internal vertices new and mutually disjoint, produces an admissible simple graph $G$. A loop is replaced by a cycle based at its incident vertex. Let $\Evec(H)$ contain both orientations of every kernel edge, with parallel edges distinguished and with two distinct orientations assigned to each loop. For $\alpha\in\Evec(H)$, write $o(\alpha)$ and $t(\alpha)$ for its origin and terminus, $\bar\alpha$ for its reverse, and $\ell_\alpha$ for the corresponding path length. Define the matrix $\mathscr{M}_G(t)$ indexed by $\Evec(H)$ by
\[
(\mathscr{M}_G(t)y)_\alpha
=t^{\ell_\alpha}y_\alpha
-\frac{1}{d_H(t(\alpha))-1}
\sum_{\substack{\beta\in\Evec(H)\\ o(\beta)=t(\alpha),\ \beta\ne\bar\alpha}}y_\beta.
\]

The next lemma reduces the computation of the characteristic polynomial of the full directed-edge nonbacktracking transition matrix to a smaller polynomial matrix defined on the kernel.
\begin{lemma}\label{lem:path-compression}
With the notation above, the characteristic polynomial of the nonbacktracking transition matrix $P_{\mathrm{nb}}(G)$ satisfies
\[
\det(tI-P_{\mathrm{nb}}(G))=\det\mathscr{M}_G(t).
\]
\end{lemma}

\begin{proof}

For each oriented kernel edge $\alpha$, list the directed-edge states along the corresponding subdivided path as
$e_{\alpha,1},e_{\alpha,2},\ldots,e_{\alpha,\ell_\alpha},$ in the direction from $o(\alpha)$ to $t(\alpha)$. In the matrix $tI-P_{\mathrm{nb}}(G)$, for $1\le j<\ell_\alpha$, the row corresponding to $e_{\alpha,j}$ represents the deterministic degree-two transition and has the form $t x_{\alpha,j} - x_{\alpha,j+1}$.
The last row on the path has the form
\[
tx_{\alpha,\ell_\alpha}
-\frac{1}{d_H(t(\alpha))-1}
\sum_{\substack{\beta:o(\beta)=t(\alpha)\\ \beta\ne\bar\alpha}}x_{\beta,1}.
\]
Replace this last row by itself plus $t$ times the preceding row, plus $t^2$ times the row before that, and so on. These are determinant-preserving row operations, and all intermediate variables cancel. The resulting last row is
\[
t^{\ell_\alpha}x_{\alpha,1}
-\frac{1}{d_H(t(\alpha))-1}
\sum_{\substack{\beta:o(\beta)=t(\alpha)\\ \beta\ne\bar\alpha}}x_{\beta,1}.
\]
Now place the unchanged rows first and the columns corresponding to the internal coordinates $x_{\alpha,2},\ldots,x_{\alpha,\ell_\alpha}$ first, in the same path order.
Order the remaining rows and columns by the same ordering of $\overrightarrow E(H)$.
The resulting matrix has the block form
\[
\begin{pmatrix}
T(t) & * \\
0 & \mathscr{M}_G(t)
\end{pmatrix},
\]
where \(T(t)\) is lower triangular with all diagonal entries equal to \(-1\), and the asterisk denotes a block whose entries do not affect the determinant. It follows that
\[
\det\bigl(tI-P_{\mathrm{nb}}(G)\bigr)
=
\varepsilon \det \mathscr{M}_G(t)
\]
for some constant $\varepsilon\in\{1,-1\}$. The polynomial on the left is monic of degree $2|E(G)|$.
In $\det\mathscr{M}_G(t)$, the unique term of highest degree is obtained by choosing $t^{\ell_\alpha}$ from every diagonal entry. Its value is $t^{2|E(G)|}$. Thus $\det\mathscr{M}_G(t)$ is also monic, and $\varepsilon=1$. All operations are polynomial row operations; no division by $t$ or by a characteristic factor is involved. Hence the identity holds at every $t$, with all algebraic multiplicities preserved.
\end{proof}

\begin{proposition}\label{prop:three-charpoly}
Let $G$ be a connected simple graph of order $n$ and size $n+1$ with $\delta(G)\geq2$, and let $\chi_{G}(t)$ denote the characteristic polynomial of its nonbacktracking transition matrix.
\begin{enumerate}[label=\textup{(\roman*)},leftmargin=2.5em]
\item If $G\cong B(a,b,r)$, $s=a+b$ and $m=s+r=n+1$, then
\begin{equation}\label{eq:barbell-char}
\chi_G(t)=\frac{1}{16}(2t^a-1)(2t^b-1)\left((2t^a-1)(2t^b-1)t^{2r}-1\right).
\end{equation}
This expression is the monic normalization of the formula in Breen et al.~\cite[Lemma~5.4]{BreenEtAl2023}.
\item If $G\cong F(a,b)$ and $s=a+b$, then
\begin{equation}\label{eq:figure-char}
\chi_G(t)=\left(t^a-\frac13\right)\left(t^b-\frac13\right)
\left(t^{a+b}-\frac{t^a+t^b+1}{3}\right).
\end{equation}
\item If $G\cong \Theta(a,b,c)$ and $s=a+b+c$, then
\begin{equation}\label{eq:theta-char}
\chi_G(t)=
\left(t^s-\frac{t^a+t^b+t^c+1}{4}\right)
\left(t^s-\frac{t^a+t^b+t^c-1}{4}\right).
\end{equation}
\end{enumerate}
\end{proposition}

\begin{proof}
By Lemma~\ref{lem:path-compression}, it suffices to compute the determinant of the compressed matrix for each kernel.
We treat the three cases separately.

\noindent\phantomsection\label{pf:5.3:i}(i) Cycle barbells. Let $x_1,x_2$ be the first-arc variables for the two orientations of the $a$-cycle, let $y_1,y_2$ be the corresponding variables for the $b$-cycle, and let $p,q$ be the variables on the connector directed from left to right and from right to left, respectively. Each branch vertex has degree three. The compressed equations are

\[
\begin{aligned}
t^a x_1=\frac{x_1+p}{2},\
t^a x_2=\frac{x_2+p}{2},\
t^r p=\frac{y_1+y_2}{2},\\
t^b y_1=\frac{y_1+q}{2},\
t^b y_2=\frac{y_2+q}{2},\
t^r q=\frac{x_1+x_2}{2}.
\end{aligned}
\]
Passing to symmetric and antisymmetric coordinates $x_\pm=(x_1\pm x_2)/2$ and $y_\pm=(y_1\pm y_2)/2$ splits the system. The antisymmetric coordinates contribute the factors $t^a-1/2$ and $t^b-1/2$. The symmetric coordinates satisfy
\[
\left(t^a-\frac12\right)x_+-\frac12p=0,
\
\left(t^b-\frac12\right)y_+-\frac12q=0,
\
t^r p-y_+=0,
\
t^r q-x_+=0.
\]
In the order $(x_+,y_+,p,q)$, the coefficient matrix of this subsystem is
\[
\begin{pmatrix}
t^a-\frac12&0&-\frac12&0\\
0&t^b-\frac12&0&-\frac12\\
0&-1&t^r&0\\
-1&0&0&t^r
\end{pmatrix}.
\]
Its determinant is
\[
\left(t^a-\frac12\right)
\left(t^b-\frac12\right)t^{2r}-\frac14.
\]
Multiplication by the two antisymmetric factors gives \eqref{eq:barbell-char}.

\noindent(ii) Figure-eight graphs.
Let $x_1,x_2$ and $y_1,y_2$ be the first-arc coordinates
corresponding to the two orientations of the $a$-cycle and
the $b$-cycle, respectively.
The common vertex has degree four, so the compressed equations are
\[
\begin{aligned}
t^a x_1=\frac{x_1+y_1+y_2}{3},\
t^a x_2=\frac{x_2+y_1+y_2}{3},\\
t^b y_1=\frac{y_1+x_1+x_2}{3},\
t^b y_2=\frac{y_2+x_1+x_2}{3}.
\end{aligned}
\]
Using the same symmetric and antisymmetric coordinates as in
part~\hyperref[pf:5.4:i]{(i)}, the compressed matrix splits into the scalar blocks
$t^a-1/3$ and $t^b-1/3$, together with the block
\[
\begin{pmatrix}
t^a-\frac13&-\frac23\\
-\frac23&t^b-\frac13
\end{pmatrix}.
\]
The determinant of the latter is
\[
\begin{aligned}
\left(t^a-\frac13\right)
\left(t^b-\frac13\right)-\frac49
&=t^{a+b}-\frac{t^a+t^b+1}{3}.
\end{aligned}
\]
Multiplying the three block determinants gives \eqref{eq:figure-char}.

\noindent (iii) Theta graphs.
Let $u,v$ be the common endpoints of the three paths. For $i=1,2,3$, let $p_i$ be the first-arc coordinate of the $i$th path directed from $u$ to $v$, and let $q_i$ be the corresponding coordinate in the reverse direction. At either endpoint, the walk chooses one of the other two paths, each with probability $1/2$. Thus the compressed equations are
\[
\begin{aligned}
t^a p_1=\frac{q_2+q_3}{2},\
t^a q_1=\frac{p_2+p_3}{2},\
t^b p_2=\frac{q_1+q_3}{2},\\
t^b q_2=\frac{p_1+p_3}{2},\
t^c p_3=\frac{q_1+q_2}{2},\
t^c q_3=\frac{p_1+p_2}{2}.
\end{aligned}
\]
Write $p=(p_1,p_2,p_3)^T,$ $q=(q_1,q_2,q_3)^T$ and put $D(t)=\operatorname{diag}(t^a,t^b,t^c)$, $R=\frac12(J_3-I_3)$,
where $J_3$ is the $3\times3$ all-ones matrix. These equations become $Dp=Rq$ and $Dq=Rp$. With $u=p+q$ and $v=p-q$, the system splits into $(D-R)u=0$ and $(D+R)v=0$. For $x=t^a$, $y=t^b$, and $z=t^c$, direct expansion gives
\[
\det(D-R)=xyz-\frac{x+y+z}{4}-\frac14
=t^s-\frac{t^a+t^b+t^c+1}{4},
\]
and
\[
\det(D+R)=xyz-\frac{x+y+z}{4}+\frac14
=t^s-\frac{t^a+t^b+t^c-1}{4}.
\]
Their product is \eqref{eq:theta-char}.
\end{proof}

\subsection{Closed formulas and extremal graphs}\label{sec:bicyclic extremal graphs}
We now use these characteristic polynomials to derive closed formulas for the directed-edge nonbacktracking Kemeny's constant. Combining the extremal result of Breen et al.~\cite{BreenEtAl2023} for cycle barbells with upper bounds for figure-eight and theta graphs, we determine the maximum of this constant among connected simple bicyclic graphs of order $n$ with minimum degree at least two and identify the unique graph attaining it.

\begin{theorem}\label{thm:three-formulas}
Let $G$ be a  bicyclic graph of order $n$ with $\delta(G)\geq 2$.
\begin{enumerate}[label=\textup{(\roman*)},leftmargin=2.5em]
\item If $G\cong B(a,b,r)$, $s=a+b$ and $m=s+r$, then
\begin{equation}\label{eq:barbell-K}
\KE(G)=\frac{2m^2+3s^2+2ab+4sr-m}{2m}.
\end{equation}
This formula was obtained by Breen et al.~\cite[Theorem~5.5]{BreenEtAl2023}, with connector length $r=k-1$.
\item If $G\cong F(a,b)$ and $s=a+b$, then
\begin{equation}\label{eq:figure-K}
\KE(G)=2s-\frac12+\frac{ab}{2s}.
\end{equation}
\item If $G\cong\Theta(a,b,c)$ and $s=a+b+c$, then
\begin{equation}\label{eq:theta-K}
\KE(G)=2s-\frac12+\frac{ab+ac+bc}{3s}.
\end{equation}
\end{enumerate}
\end{theorem}

\begin{proof}
We apply Lemma~\ref{lem:char-derivative} to the characteristic polynomials in Proposition~\ref{prop:three-charpoly}.

\noindent\phantomsection\label{pf:5.4:i}(i) Cycle barbell. Put $A(t)=2t^a-1$, $B(t)=2t^b-1$, and $C(t)=A(t)B(t)t^{2r}-1$. By \eqref{eq:barbell-char}, $\chi_G(t)=A(t)B(t)C(t)/16$. Since $C(1)=0$, write $C(t)=(t-1)D(t)$. Differentiating at $t=1$ gives
$D(1)=C'(1)$ and $D'(1)=C''(1)/2$. Moreover, $A(1)=B(1)=1$, $A'(1)=2a$, $B'(1)=2b$, $C'(1)=2m$, and

\[
\begin{aligned}
C''(1)
&=A''(1)+B''(1)+2A'(1)B'(1)
  +4r\bigl(A'(1)+B'(1)\bigr)+2r(2r-1)\\
&=2a(a-1)+2b(b-1)+8ab+8rs+4r^2-2r.
\end{aligned}
\]
Applying Lemma~\ref{lem:char-derivative} to $\chi_G(t)/(t-1)=A(t)B(t)D(t)/16$, we obtain
\[
\begin{aligned}
\KE(B(a,b,r))
&=\frac{A'(1)}{A(1)}
 +\frac{B'(1)}{B(1)}
 +\frac{D'(1)}{D(1)}\\
&=2s+\frac{C''(1)}{2C'(1)}\\
&=2s+
\frac{2a(a-1)+2b(b-1)+8ab+8rs+4r^2-2r}{4m}\\
&=\frac{2m^2+3s^2+2ab+4sr-m}{2m},
\end{aligned}
\]
where the last equality uses $a+b=s$ and $s+r=m$. This proves  \eqref{eq:barbell-K}.

\noindent (ii) Figure-eight graph. Let $F(t)=t^s-(t^a+t^b+1)/3$, where $s=a+b$. By  \eqref{eq:figure-char}, $\chi_G(t)=(t^a-\tfrac13)(t^b-\tfrac13)F(t)$. We have $F(1)=0$, $F'(1)=2s/3$, and
\[
F''(1)=s(s-1)-\frac{a(a-1)+b(b-1)}{3}.
\]
As in part~\hyperref[pf:5.4:i]{(i)}, Lemma~\ref{lem:char-derivative} gives
\begin{align*}
\KE(F(a,b))
&=\frac{a}{1-1/3}+\frac{b}{1-1/3}+\frac{F''(1)}{2F'(1)}\\
&=\frac{3s}{2}+\frac{3s(s-1)-a(a-1)-b(b-1)}{4s}\\
&=2s-\frac12+\frac{ab}{2s},
\end{align*}
where the last equality follows from $a^2+b^2=s^2-2ab$. This proves \eqref{eq:figure-K}.

\noindent (iii) Theta graphs. Put $F_+(t)=t^s-(t^a+t^b+t^c+1)/4$ and $F_-(t)=t^s-(t^a+t^b+t^c-1)/4.$ By~\eqref{eq:theta-char}, $\chi_G(t)=F_+(t)F_-(t)$. Then $F_+(1)=0$, $F_-(1)=1/2$, $F_+'(1)=F_-'(1)=3s/4$, and
\[
F_+''(1)
=
s(s-1)-\frac{a(a-1)+b(b-1)+c(c-1)}{4}.
\]
Using $a^2+b^2+c^2=s^2-2(ab+ac+bc)$ gives
\begin{align*}
\KE(\Theta(a,b,c))
&=\frac{F_-'(1)}{F_-(1)}+\frac{F_+''(1)}{2F_+'(1)}\\
&=\frac{3s}{2}+\frac{4s(s-1)-a(a-1)-b(b-1)-c(c-1)}{6s}\\
&=2s-\frac12+\frac{ab+ac+bc}{3s},
\end{align*}
which is \eqref{eq:theta-K}.
\end{proof}

We next recall the extremal result of Breen et al.~\cite[Theorem~5.7]{BreenEtAl2023} for cycle barbells before extending it to all connected simple bicyclic graphs of a given order with minimum degree at least two.

\begin{lemma}[{Breen et al.~\cite[Theorem~5.7]{BreenEtAl2023}}]\label{lem:barbell-max}
Among all cycle barbells of order $n\ge 6$, $\KE$ is uniquely maximized, up to isomorphism, by
\[
B\left(\left\lceil\frac n2\right\rceil,\left\lfloor\frac n2\right\rfloor,1\right)
=CB\left(2,\left\lceil\frac n2\right\rceil,\left\lfloor\frac n2\right\rfloor\right).
\]
Its value is
\begin{equation}\label{eq:Bn}
B_n=
\begin{cases}
\dfrac{11n^2+14n+2}{4(n+1)},&n\text{ even},\\[7pt]
\dfrac{11n^2+14n+1}{4(n+1)},&n\text{ odd}.
\end{cases}
\end{equation}
\end{lemma}

\begin{proof}
We include a proof that treats both parities and gives the equality conditions. Let $G=B(a,b,r)$ and put $s=a+b$. Since $n=s+r-1$, we have $m=s+r=n+1$. The terms $2m^2-m$ and the denominator in \eqref{eq:barbell-K} are fixed. It therefore suffices to maximize
\begin{equation}\label{eq:Phi}
\Phi(a,b,r)=3s^2+2ab+4sr=-s^2+2ab+4ms.
\end{equation}
If $r\ge 2$, replace $(a,b,r)$ by $(a+1,b,r-1)$. This preserves $n$ and gives another valid cycle barbell. The change in \eqref{eq:Phi} is
\[
\Phi(a+1,b,r-1)-\Phi(a,b,r)=4m-2a-1>0.
\]
Thus every maximizer has $r=1$ and $a+b=n$. For this fixed sum,
\[
ab=\frac{n^2-(a-b)^2}{4}\le\left\lfloor\frac{n^2}{4}\right\rfloor,
\]
with equality if and only if $|a-b|\le 1$. For $n\ge 6$, the corresponding balanced cycle lengths are both at least three. Hence the maximizing graph is unique up to isomorphism. Substituting $r=1$, $s=n$, and $ab=\lfloor n^2/4\rfloor$ into \eqref{eq:barbell-K} gives
\[
B_n=\frac{5n^2+7n+1+2\lfloor n^2/4\rfloor}{2(n+1)},
\]
which is \eqref{eq:Bn}.
\end{proof}

To compare $B_n$ with the corresponding values for the other two graph families, we establish upper bounds for the
nonbacktracking Kemeny's constant of figure-eight and theta graphs.
\begin{lemma}\label{lem:figure-theta-upper}
Let $G$ be a  bicyclic graph of order $n$ with $\delta(G)\geq 2$.
\begin{enumerate}[label=\textup{(\roman*)},leftmargin=2.5em]
\item If $G\cong F(a,b)$, then
\begin{equation}\label{eq:figure-upper}
\KE(G)\le \frac{17n+13}{8}.
\end{equation}
\item If $G\cong\Theta(a,b,c)$, then
\begin{equation}\label{eq:theta-upper}
\KE(G)\le \frac{38n+29}{18}.
\end{equation}
\end{enumerate}
\end{lemma}

\begin{proof}
(i) Since $G\cong F(a,b)$, we have $s=a+b=n+1$. Combining \eqref{eq:figure-K} with inequality $ab\le s^2/4$ yields
\[
\KE(G)\le 2s-\frac12+\frac{s}{8}
=\frac{17s}{8}-\frac12
=\frac{17n+13}{8}.
\]
(ii) For $G\cong\Theta(a,b,c)$, again $s=a+b+c=n+1$. The inequality $ab+ac+bc\le s^2/3$ follows from $(a-b)^2+(a-c)^2+(b-c)^2\ge 0$. Substituting it into \eqref{eq:theta-K} gives
\[
\KE(G)\le 2s-\frac12+\frac{s}{9}
=\frac{19s}{9}-\frac12
=\frac{38n+29}{18}.
\]
\end{proof}

\begin{theorem}\label{thm:bicyclic-global}
Let $G$ be a  bicyclic graph of order $n$ with $\delta(G)\geq 2$.
\begin{enumerate}[label=\textup{(\roman*)},leftmargin=2.5em]
\item If $n=4$, then $G\cong\Theta(1,2,2)$ and $\KE(G)=301/30.$
\item If $n=5$, then $\KE(G)\le 49/4,$ with equality if and only if $G\cong F(3,3)$.
\item If $n\ge 6$, then $\KE(G)\le B_n,$ where $B_n$ is given by \eqref{eq:Bn}, with equality if and only if  $G \cong \mathrm{CB}(2, \lceil n/2 \rceil, \lfloor n/2 \rfloor)$.
\end{enumerate}
\end{theorem}

\begin{proof}
By Lemma~\ref{lem:bicyclic-classification}, $G$ is isomorphic to exactly one of a cycle barbell, a figure-eight graph, or a theta graph. We split the proof according to the order $n$.

\textbf{Case 1.} $n = 4$.

In a simple graph, the minimum order of a cycle barbell is six, and the minimum order of a figure-eight graph is five. Thus, neither of these structures is possible for $n=4$. A theta graph on 4 vertices has path lengths summing to $n+1=5$. Since at most one path can have length one, the only possibility up to permutation is $(1,2,2)$. Formula~\eqref{eq:theta-K} then gives
\[
\mathcal{K}_E^{\mathrm{nb}}(\Theta(1,2,2)) = 2\cdot 5 - \frac{1}{2} + \frac{2 + 2 + 4}{3\cdot 5} = \frac{301}{30}.
\]

\textbf{Case 2.} $n = 5$.

Similarly, a cycle barbell requires at least $6$ vertices, so it is impossible. The only figure-eight graph of order $5$ is $F(3,3)$, for which \eqref{eq:figure-K} gives
\[
\mathcal{K}_E^{\mathrm{nb}}(F(3,3)) = 12 - \frac{1}{2} + \frac{9}{12} = \frac{49}{4}.
\]
Every theta graph satisfies the upper bound \eqref{eq:theta-upper}, which for $n = 5$ yields
\[
\mathcal{K}_E^{\mathrm{nb}}(\Theta(a,b,c)) \leq \frac{38\cdot 5 + 29}{18} = \frac{73}{6} < \frac{49}{4}.
\]
Thus, $F(3,3)$ is the unique maximizer.

\textbf{Case 3.} $n \geq 6$.

By Lemma~\ref{lem:barbell-max}, the maximum among cycle barbells is $B_n$, attained uniquely by the balanced barbell with a one-edge connector. To compare $B_n$ with the other two families, we employ the parity-independent lower estimate
\[
B_n \geq \frac{11n^2 + 14n + 1}{4(n + 1)}.
\]
Using the upper bound \eqref{eq:figure-upper} for figure-eight graphs, we obtain
\[
B_n - \frac{17n + 13}{8} \geq \frac{2(11n^2 + 14n + 1) - (17n + 13)(n + 1)}{8(n + 1)} = \frac{5n^2 - 2n - 11}{8(n + 1)} > 0.
\]
For theta graphs, using the upper bound \eqref{eq:theta-upper}, we get
\[
B_n - \frac{38n + 29}{18} \geq \frac{9(11n^2 + 14n + 1) - 2(38n + 29)(n + 1)}{36(n + 1)} = \frac{23n^2 - 8n - 49}{36(n + 1)} > 0.
\]
The two numerators are increasing for $n\ge 6$ and take the positive values $157$ and $731$, respectively, at $n=6$. Consequently, no figure-eight or theta graph can attain $B_n$. The equality characterization then follows immediately from Lemma~\ref{lem:barbell-max}.
\end{proof}

\section{Concluding remarks}\label{sec:conclusion}
In this paper, we answer two questions of Breen et al.~\cite{BreenEtAl2023, BreenEtAl2026} concerning the extremal growth of nonbacktracking Kemeny's constant by establishing matching bounds of cubic order for both the directed-edge and vertex first-hitting-time constants. The lower bounds rely on a construction of two cliques joined by a chain of four-cycles, together with estimates for crossing probabilities and waiting times between successive attempts. The upper bounds are obtained through additive reversibilization and effective-resistance estimates. A comparison between the two constants transfers the lower bound from the vertex constant to the directed-edge constant and the upper bound in the opposite direction. We also extend the extremal result of Breen et al.~\cite{BreenEtAl2023} for cycle barbells to all connected simple bicyclic graphs with minimum degree at least two.

A natural open problem is to determine the leading asymptotics of $M_E(n)$ and $M_V(n)$ and  characterize the asymptotically extremal graph families. It would also be of interest to determine which connected simple graphs of prescribed order and minimum degree at least two maximize $\KE(G)$ for a fixed cyclomatic number greater than two.

\section{Declaration of competing interest}\label{section7}
		The authors declare that they have no known competing financial interests or personal relationships that could have appeared to influence the work reported in this paper.
\section{Data availability}\label{section8}
		No data were used for the research described in the article.
\section{Acknowledgments}\label{section9}
	    The authors would like to thank the anonymous referees for their careful reading of the manuscript and valuable comments. The support from the National Natural Science Foundation of China (grant no. 12671419), the Special Funds for Taishan Scholar Project of Shandong Province (grant no. tstp202607065), and the Graduate Innovation Foundation of Yantai University (grant no. GGIFYTU2616) is gratefully acknowledged.

\section{Declaration on the use of AI}
       During the preparation of this manuscript, the authors used ChatGPT to assist with English language editing and to check selected mathematical arguments and calculations. The authors independently verified these arguments and calculations, reviewed the final manuscript, and take full responsibility for its content.

\end{document}